\documentclass[preprint, 12pt]{elsarticle}
\usepackage{graphicx} 
\usepackage{amsfonts,amsmath,amssymb,amsthm}
\usepackage{hyperref}
\usepackage{mathtools}
\usepackage{nicematrix}
\usepackage{float}
\usepackage{caption}
\usepackage{subcaption}
\numberwithin{equation}{section}
\allowdisplaybreaks

\begin{document}
\title{\textbf{A Schauder Basis of Edelstein Hidden-Variable Fractal Interpolation Functions}}
\author[1]{Aiswarya Thekkeettil\corref{cor1}}%
\ead{aiswaryasidhu8113@gmail.com}
\author[1]{Srijanani Anurag Prasad}
\ead{srijanani@iittp.ac.in}
\cortext[cor1]{Corresponding author}
\affiliation[1]{organization={Department of Mathematics and Statistics, Indian Institute of Technology Tirupati},
country={India}}
\date{}
\newtheorem{proposition}{Proposition}
\newtheorem{theorem}{Theorem}
\newtheorem{definition}{Definition}
\newtheorem{example}{Example}
\newtheorem{remark}{Remark}
\newtheorem{corollary}{Corollary}
\newtheorem{lemma}{Lemma}

\begin{abstract}
 A Schauder basis for $C[0,1]$ consisting of Edelstein hidden-variable fractal interpolation functions (EHVFIFs) is constructed. The basis functions are obtained as suitable fractal perturbations of the classical Schauder basis. Under appropriate conditions on the vertical scaling functions, the perturbations are sufficiently small in the uniform norm to preserve the Schauder basis property. This establishes a basis representation of continuous functions by EHVFIFs.
\end{abstract}
\begin{keyword}
Schauder Basis \sep Edelstein Contraction \sep Fractal Interpolation Function 
\vspace{2mm}
\end{keyword}
\maketitle

\section{Introduction}
From the perspectives of functional analysis and approximation theory, the study of the structural properties of function spaces generated by fractal interpolation functions provides a natural framework for understanding their approximation capabilities and stability. In this context, the notion of a Schauder basis plays a central role in representing the elements of infinite-dimensional function spaces~\cite{semadeni2006schauder}. A Schauder basis enables every element of a Banach space to be uniquely expressed as a convergent series of its elements, thereby providing both a structural description of the space and a mechanism for approximation. In the context of fractal interpolation, this raises the natural question of whether families of fractal functions can themselves serve as basis systems for classical function spaces. 

The connection between fractal functions and Schauder basis theory has been investigated in the setting of affine fractal functions. In particular, Navascues et. al. established the existence of a Schauder basis consisting of affine fractal functions based on Banach contractions for the space of continuous functions in~\cite{navascues2007construction}. This result demonstrates that fractal perturbations of classical basis functions can retain the fundamental properties required of a basis while incorporating the self-referential structure characteristic of fractal functions. It also motivates the consideration of analogous basis constructions for more general classes of fractal interpolation functions.

Among the various generalisations of fractal interpolation, Edelstein hidden-variable fractal interpolation functions (EHVFIFs) provide a flexible framework in which the hidden-variable component introduces additional degrees of freedom into the construction. Despite the growing interest in such generalised fractal interpolation schemes, their functional-analytic properties remain comparatively less explored. In particular, questions concerning basis representations, approximation, and the stability of EHVFIFs under perturbations have not been fully addressed. The investigation of basis properties for EHVFIFs is therefore relevant to the development of a functional-analytic framework for these functions and their associated approximation schemes.

The principal objective of this work is the construction of a Schauder basis for the Banach space of continuous real-valued functions on a closed and bounded interval, with the basis elements obtained as EHVFIFs. In particular, conditions under which suitably constructed families of EHVFIFs possess the Schauder basis property are identified. The resulting basis construction establishes a connection between the self-referential structure of EHVFIFs and the representation theory of infinite-dimensional Banach spaces.

The paper is organised as follows: Section~\ref{prelims} presents the necessary definitions and notations and recalls the construction of Edelstein hidden-variable fractal interpolation functions. Section~\ref{Basissec} contains the main results concerning the construction of Schauder bases generated by EHVFIFs and the verification of the corresponding basis properties.

\section{Preliminaries}\label{prelims}
This section recalls the construction of Edelstein hidden-variable fractal interpolation functions (EHVFIFs) and introduces a few definitions, propositions, and notations required in the sequel.

Let $V=\{(t_j,u_j)\in I\times\mathbb{R}: j=0,1,\ldots,N\}$ be a set of interpolation data, where $t_0<t_1<\cdots<t_N. $ The corresponding generalized data set is defined by $V^*=\{(t_j,u_j,v_j)\in I\times\mathbb{R}^2: j=0,1,\ldots,N\}$ where $\{v_j\}_{j=0}^N$ represents the hidden-variable data. Let $I=[t_0,t_N]$, $I_j=[t_{j-1},t_j]$ for $j=1,\ldots,N$, and  $L_j:I\to I_j$ be contractive homeomorphisms given by 
\begin{align}\label{Ljdefn}
L_j(t)= \frac{t_j-t_{j-1}}{t_N-t_0}  (t - t_0) + t_{j-1}.
\end{align}
Let $F_j:I\times\mathbb{R}^2\to\mathbb{R}^2$ be functions given by
\begin{align}\label{F_jdefn}
F_j(t,u,v)=D_j(t)S_j(u,v)+Q_j(t),
\end{align}
where
\renewcommand{\arraystretch}{1.3}
\[ 
D_j(t)= \begin{bmatrix} \alpha_j(t)& \beta_j(t)\\ \gamma_j(t)& \delta_j(t) \end{bmatrix},\quad
S_j(u,v)= \begin{bmatrix} s_j(u)\\ r_j(v) \end{bmatrix},\quad
Q_j(t)= \begin{bmatrix} p_j(t)\\ q_j(t) \end{bmatrix}, \] 
in which $\alpha_j,\beta_j,\gamma_j,\delta_j, p_j $ and $q_j$  are Lipschitz functions such that \\ $\|\alpha_j\|_\infty +\|\gamma_j\|_\infty\leq 1, \quad \|\beta_j\|_\infty+\|\delta_j\|_\infty\leq 1.$  In order to construct a continuous function, the functions $F_j$ are assumed to satisfy the following conditions: $$F_j(t_0,u_0,v_0)=(u_{j-1},v_{j-1}) \quad  \text{and} \quad  F_j(t_N,u_N,v_N)=(u_j,v_j).$$ Also, $s_j$ and $r_j$ are real valued Edelstein contractions on $\mathbb{R}$.   Thus, $F_j$ are Edelstein contractions with respect to the Manhattan metric in the second and third variables. The iterated function system (IFS) to construct an Edelstein Hidden Variable Fractal Interpolation Function (EHVFIF) is defined as
\[
\mathcal{I}=\{I\times K, \omega_j: j=1,\ldots,N\},
\]
where $K\subset\mathbb{R}^2$ is a compact set such that $F_j(I\times K)\subset K$ and $\omega_j(t,u,v)=(L_j(t),F_j(t,u,v)).$ 

Suppose $\mathcal{C}(I,\mathbb{R}^2)$ denote the space of $\mathbb{R}^2$-valued continuous functions on $I$ equipped with Manhattan metric,  $\mathcal{C}_e(I,\mathbb{R}^2)=\{h\in \mathcal{C}(I,\mathbb{R}^2) : h(t_0)=(u_0,v_0), \ h(t_N)=(u_N,v_N)\}$ and $\mathcal{C}_d(I,\mathbb{R}^2)=\{h\in \mathcal{C}_e(I,\mathbb{R}^2) : h(t_j)=(u_j,v_j),\   j=1,\ldots,N-1\}.$  The following result gives the existence and uniqueness of the vector-valued fractal interpolation function. 

\begin{proposition}~\cite{aiswarya2026}\label{RBoperatorthm}
The Read–Bajraktarevi\'{c} operator $\mathcal{R}:\mathcal{C}(I,\mathbb{R}^2)\to \mathcal{C}(I,\mathbb{R}^2)$ defined by $\mathcal{R}h(t)=F_j(L_j^{-1}(t),h(L_j^{-1}(t))), \  \mbox{for}\ t\in I_j$ maps an element of $\mathcal{C}_e(I,\mathbb{R}^2)$ to $\mathcal{C}_d(I,\mathbb{R}^2)$ and admits a unique fixed point $f\in \mathcal{C}_d(I,\mathbb{R}^2)$. Moreover, the mappings $\omega_j$ are Edelstein contractions with respect to a metric equivalent to the Euclidean metric, and the graph of $f$ is the attractor of the IFS $\mathcal{I}$.
\end{proposition}

The first component of the fixed point in Proposition~\ref{RBoperatorthm} provides the fractal interpolation function of interest. 

\begin{definition}~\cite{aiswarya2026}
The first component $f_1$ of the vector-valued fixed point $f$ is called the \emph{Edelstein Hidden Variable Fractal Interpolation Function (EHVFIF)} associated with the data set $\{(t_j,u_j):j=0,1,\ldots, N\}$.
\end{definition}

The following proposition is required to demonstrate the uniqueness of the coefficients in the proposed basis expansion.
\begin{proposition}\label{Tinvprop}\cite{cheney1966introduction}
If $T$ is a linear operator from a Banach space to itself with $\|T\|<1$, then $(I-T)^{-1}$ exists and is bounded.
\end{proposition}

\section{Basis consisting of EHVFIFs}\label{Basissec}
In this section, the existence of a basis consisting of Edelstein hidden variable fractal interpolation functions for the space of all real-valued continuous functions on the interval $I$ is established. Throughout this section, $[a,b]=[0,1]$ for ease of computations.

\begin{definition}
A Schauder basis~\cite{cheney1966introduction} for a normed linear space $V$ over a field $F$ is a (finite or infinite) sequence $\{g_1,g_2,\ldots\}$ such that each element $f\in V$ can be written uniquely as $f=\sum\limits_{n=1}^{\infty}e_ng_n, \ e_n\in F$.     
\end{definition} 

Consider a dense sequence of distinct points in $[0,1]$, denoted by $\{c_n\}_{n=0}^{\infty}$ with $c_0=0$ and $c_1=1$. For each $k\in\mathbb{N}$, define the $k^{th}$ set $\mathcal{P}_k=\{t_0,t_1,\ldots,t_k\}$ of $[0,1]$ consisting of $k+1$ points from $\{c_n\}_{n=0}^{\infty}$ as follows:\\
For $k=1,\ \mathcal{P}_1=\{t_0=c_0,t_1=c_1\}$.\\
For $k=2,\ \mathcal{P}_2=\{t_0=c_0,t_1=c_2,t_2=c_1\}$.\\
For $k=3, \ \mathcal{P}_3=\{t_0=c_0,t_1,t_2,t_3=c_1\},$ where $t_1$ and $t_2$ are chosen from $\{c_2,c_3\}$ such that $t_1<t_2.$ \\
In general, for $k=N, \ \mathcal{P}_N=\{t_0=c_0,t_1,t_2,\ldots,t_N=c_1\},$ and $t_1,t_2,\ldots,t_{N-1}$ are chosen from $\{c_2,c_3,\ldots,c_N\}$ such that $t_j<t_{j+1}$ for $j=1,2,\ldots,N-1.$ Thus the sets are chosen successively so that $P_{k-1}\subset P_k$ and $P_k\setminus P_{k-1}$ contains exactly one point.

The functions $h^k$ on $[0,1]$ are defined as follows:\\
For $k=0$ let $h^0(t)=\frac{1}{4}$.\\
For $k=1$ let $h^1(t)=\frac{t}{8}$.\\
For $k\geq 2$, consider the sub-intervals of $[0,1]$ created by the points in  $\mathcal{P}_k$. Then, there exists exactly one point $t_p$ in $\mathcal{P}_k$ which is not in $\mathcal{P}_{k-1}$. Define $h^k$ for $k \geq 2$ as 
\begin{equation*}
h^k(t)= \begin{cases}
       \frac{t-t_{p-1}}{2^{k+2}(t_p-t_{p-1})} &\text{if } t\in [t_{p-1},t_p)\\
       \frac{1}{2^{k+2}} &\text{if } t=t_p\\
       \frac{t_{p+1}-t}{2^{k+2}(t_{p+1}-t_p)} &\text{if } t\in (t_p,t_{p+1}]\\
       0 &\text{elsewhere}.
    \end{cases}
\end{equation*}
Note that each $h^k$ is a continuous and piecewise linear function. Moreover,
\[
\|h_k\|_{\infty}=\frac{1}{2^{k+2}}, \qquad k\geq2.
\]
The sequence $\{h_k\}_{k=0}^{\infty}$ is a scaled version of the classical Schauder basis for the space of all real-valued continuous functions, $\mathcal{C}[0,1]$, as given in \cite{cheney1966introduction}. Hence, for every $g\in\mathcal{C}[0,1]$, there exists a unique sequence of scalars $\{d_k(g)\}_{k=0}^{\infty}$ such that
$$g=\sum\limits_{k=0}^\infty d_k(g)h^k,$$
where the series converges uniformly. The corresponding coefficients satisfy
\begin{equation}\label{bound for d_k}
    |d_k(g)|\leq 2\times 2^{k+2}\|g\|_{\infty}, ~\forall\ k\in \mathbb{N}.
\end{equation}

Using the functions $h^k$, a Schauder basis consisting of Edelstein hidden variable fractal interpolation functions is constructed. In order to obtain that basis, the first two functions in the sequence $\{h^k\}$ are shown to be  EHVFIFs for appropriate choices of vertical scaling functions.  The following lemma proves that a constant function can be obtained as an EHVFIF.

\begin{lemma}\label{lem-const}
Let $u_j=v_j=c$ for all $j=0,1,\ldots,N$ in the generalised data set $V^*$. Let the maps $\alpha_j,\beta_j,\gamma_j,\delta_j,p_j$, and $q_j$ be affine functions appearing in $F_j$ as defined in Eq.~\eqref{F_jdefn}. Then, the EHVFIF resulting from the corresponding IFS $\mathcal{I}=\{I\times K, \omega_j: j=1,\ldots,N\}$ is the constant function $f_1(t)=c$. 
\end{lemma}
\begin{proof}
Consider the generalised data set $V^*=\{(t_j,c,c):j=0,1,\ldots,N\}$ and the maps $L_j$ and $F_j$ as defined in Eq.~\eqref{Ljdefn} and Eq.~\eqref{F_jdefn}, respectively. Additionally, assume that the vertical scaling functions $\alpha_j,\beta_j,\gamma_j$ and $\delta_j$ are affine maps. Let $p_j(t)$ and $q_j(t)$ be defined as follows:
\begin{align*}
p_j(t)&=[(\alpha_j(0)-\alpha_j(1))s_j(c)+(\beta_j(0)-\beta_j(1))r_j(c)]\ t+c-\alpha_j(0)s_j(c)-\beta_j(0)r_j(c),\\
q_j(t)&=[(\gamma_j(0)-\gamma_j(1))s_j(c)+(\delta_j(0)-\delta_j(1))r_j(c)]\ t+c-\gamma_j(0)s_j(c)-\delta_j(0)r_j(c).
\end{align*}
Then, the function $f(t)=(c,c)$ satisfies the self-referential equation
$$f(t)=F_j(L_j^{-1}(t),f(L_j^{-1}(t))).$$
Since the IFS $\mathcal{I}$ has a unique vector-valued FIF, it follows that $f(t)=(c,c)$ is the vector-valued FIF corresponding to the IFS $\mathcal{I}$ and the generalised data set $V^*$. Consequently, $f_1(t)=c$ is the EHVFIF corresponding to the IFS $\mathcal{I}$ and the generalised data set $V^*$.
\end{proof}

\noindent The following lemma constructs the linear function $h^{1}$ as an EHVFIF.
\begin{lemma}\label{lem-lf}
Let $u_j=v_j=\frac{t_j}{8}$ for all $j=0,1,\ldots,N$ in the generalised data set $V^*$. Let the maps $p_j$ and $q_j$ in Eq.~\eqref{F_jdefn} be affine maps and the maps $\alpha_j,\beta_j,\gamma_j,\delta_j, s_j$ and $r_j$ be such that $\alpha_j(t)s_j(u)+\beta_j(t)r_j(u)$ and $\gamma_j(t)s_j(u)+\delta_j(t)r_j(u)$ are affine maps. Then, the EHVFIF resulting from the corresponding IFS $\mathcal{I}=\{I\times K, \omega_j: j=1,\ldots,N\}$ is the function $f_1(t)=\frac{t}{8}$.
\end{lemma}
\begin{proof}
Consider the generalised data set $V^*=\{(t_j,\frac{t_j}{8},\frac{t_j}{8}):j=0,1,\ldots,N\}$ and the maps $L_j$ and $F_j$ as defined in Eq.~\eqref{Ljdefn} and Eq.~\eqref{F_jdefn}, respectively. Let $p_j(t)$ and $q_j(t)$ be defined as follows:
\begin{align*}
p_j(t)=&(\frac{t_{j-1}-t_j}{8}+\alpha_j(1)s_j(\frac{1}{8})+\beta_j(1)r_j(\frac{1}{8})-\alpha_j(0)s_j(0)-\beta_j(0)r_j(0))t\\
&+\frac{t_{j-1}}{8}-\alpha_j(0)s_j(0)-\beta_j(0)r_j(0),\\
q_j(t)=&(\frac{t_{j-1}-t_j}{8}+\gamma_j(1)s_j(\frac{1}{8})+\delta_j(1)r_j(\frac{1}{8})-\gamma_j(0)s_j(0)-\delta_j(0)r_j(0))t\\
&+\frac{t_{j-1}}{8}-\gamma_j(0)s_j(0)-\delta_j(0)r_j(0).
\end{align*}
Then, the function $f(t)=(\frac{t}{8},\frac{t}{8})$ satisfies the self-referential equation
$$f(t)=F_j(L_j^{-1}(t),f(L_j^{-1}(t))).$$
Since the IFS $\mathcal{I}$ has a unique vector-valued FIF, it follows that $f(t)=(\frac{t}{8},\frac{t}{8})$ is the vector-valued FIF corresponding to the IFS $\mathcal{I}$ and the generalised data set $V^*$. Consequently, $f_1(t)=\frac{t}{8}$ is the EHVFIF corresponding to the IFS $\mathcal{I}$ and the generalised data set $V^*$.
\end{proof}

The preceding lemmas show that the basic functions $h^0$ and $h^1$ can be realised as EHVFIFs. The following theorem constructs an EHVFIF corresponding to each $h^k$ for each $k\geq2$, and estimates its distance from $h^k$. 

\begin{theorem}\label{thm-ehvfif}
There exists an EHVFIF $g_1^k$ corresponding to each $h^k$ for each $k\geq2$ such that 
\begin{align}
 \|g^k_1-h^k\|_{\infty} &<\frac{(1-\delta_k)(\alpha_k+\beta_k)+\beta_k(\gamma_k+\delta_k)}{2^{k+2}\big((1-\alpha_k)(1-\delta_k)-\beta_k\gamma_k\big)},\label{RHSoCDetc}
\end{align} 
where $\alpha_k=\max\limits_{j=1,\ldots,k}\|\alpha_{j,k}\|_\infty, \quad  \beta_k=\max\limits_{j=1,\ldots,k}\|\beta_{j,k}\|_\infty, \quad  \gamma_k=\max\limits_{j=1,\ldots,k}\|\gamma_{j,k}\|_\infty, \quad \delta_k=\max\limits_{j=1,\ldots,k}\|\delta_{j,k}\|_\infty$ and $(1-\alpha_k)(1-\delta_k)-\beta_k\gamma_k>0$. 
\end{theorem}
\begin{proof}
 For $k=0$ and $k=1$ let $g_1^0=h^0$ and $g_1^1=h^1$. For a fixed integer $k\geq 2$, let $D_k=\{(t_j,u_j,v_j)=(t_j,h^k(t_j),h^k(t_j))\}$ be a generalised data set, where $t_j\in \mathcal{P}_k$ for $j=0,1,\ldots,k$. Note that $h^k$ is the polygonal function passing through $(t_j,u_j)$ as well as $(t_j,v_j)$ for $j=0,1,\ldots, k$. For each $k \geq 2$, let $I=[0,1]$ and $I_{j,k}=[t_{j-1},t_j]$ for $j=1,2,\ldots,k$. For each $k \geq 2$, define $L_{j,k}:I\rightarrow I_{j,k}$ and $F_{j,k}:I\times \mathbb{R}^2\rightarrow\mathbb{R}^2$ as:
 \begin{align*}
     L_{j,k}(t)&=(t_j-t_{j-1})t+t_{j-1},\\
     F_{j,k}(t,u,v)&=D_{j,k}(t)S_{j,k}(u,v)+Q_{j,k}(t),
 \end{align*}
 where
\renewcommand{\arraystretch}{1.3}
 \[ 
D_{j,k}(t)= \begin{bmatrix} \alpha_{j,k}(t)& \beta_{j,k}(t)\\ \gamma_{j,k}(t)& \delta_{j,k}(t) \end{bmatrix},\quad
S_{j,k}(u,v)= \begin{bmatrix} s_{j,k}(u)\\ r_{j,k}(v) \end{bmatrix},\quad
Q_{j,k}(t)= \begin{bmatrix} p_{j,k}(t)\\ q_{j,k}(t) \end{bmatrix}. \]
The functions $\alpha_{j,k},\beta_{j,k},\gamma_{j,k},$ and $\delta_{j,k}$ are Lipschitz functions such that $\|\alpha_{j,k}\|_\infty +\|\gamma_{j,k}\|_\infty\leq 1, \quad \|\beta_{j,k}\|_\infty+\|\delta_{j,k}\|_\infty\leq 1$. The Lipschitz functions $p_{j,k} $ and $q_{j,k}$ are defined as:
\begin{align*}
    p_{j,k}(t)&=h^k(L_{j,k}(t))-\alpha_{j,k}(t)s_{j,k}(0)-\beta_{j,k}(t)r_{j,k}(0),\\
    q_{j,k}(t)&=h^k(L_{j,k}(t))-\gamma_{j,k}(t)s_{j,k}(0)-\delta_{j,k}(t)r_{j,k}(0),
\end{align*}
and the functions $s_{j,k}$ and $r_{j,k}$ are Edelstein contractions. The iterated function system (IFS) to construct a basis of Edelstein Hidden Variable Fractal Interpolation Function (EHVFIF) is defined as
\[
\mathcal{I}_k=\{I\times K, \omega_{j,k}: j=1,\ldots,k\},
\]
where $K\subset\mathbb{R}^2$ is a compact set such that $F_{j,k} (I\times K)\subset K$ and $\omega_{j,k}(t,u,v)=(L_{j,k}(t),F_{j,k}(t,u,v)).$ 

Let $g^k=(g_1^k,g_2^k)$ be the fixed point of the R.B. operator $\mathcal{R} : C(I,\mathbb{R}^2)\rightarrow C(I,\mathbb{R}^2)$ given by
\begin{equation}
\mathcal{R}h(t)=F_{j,k}(L_{j,k}^{-1}(t),h(L_{j,k}^{-1}(t)))~\text{ for }~t\in I_{j,k}~\text{ and }~j=1,2,\ldots, k, \label{RBdefn}
\end{equation}
Then, $g_1^k$ and $g_2^k$ satisfy the following self-referential equations:
\begin{align*}
g_1^k(t)&=\alpha_j(L_{j,k}^{-1}(t))s_{j,k}(g^k_1(L_{j,k}^{-1}(t)))+\beta_{j,k}(L_{j,k}^{-1}(t))r_{j,k}(g^k_2(L_{j,k}^{-1}(t)))+p_{j,k}(L_{j,k}^{-1}(t)),\\
g_2^k(t)&=\gamma_{j,k}(L_{j,k}^{-1}(t))s_{j,k}(g^k_1(L_{j,k}^{-1}(t)))+\delta_{j,k}(L_{j,k}^{-1}(t))r_{j,k}(g^k_2(L_{j,k}^{-1}(t)))+q_{j,k}(L_{j,k}^{-1}(t)),
\end{align*}
for all $t\in I_{j,k}$ and $j=1,2,\ldots,k.$
Now,
    \begin{align*} 
        |g^k_1(t)-h^k(t)|&=
        |\alpha_{j,k}(L_{j,k}^{-1}(t))s_{j,k}(g^k_1(L_{j,k}^{-1}(t)))+\beta_{j,k}(L_{j,k}^{-1}(t))r_{j,k}(g^k_2(L_{j,k}^{-1}(t)))\\
        &\hspace{5cm}+p_{j,k}(L_{j,k}^{-1}(t))-h^k(t)|\\
         &=|\alpha_{j,k}(L_{j,k}^{-1}(t))s_{j,k}(g^k_1(L_{j,k}^{-1}(t)))+\beta_{j,k}(L_{j,k}^{-1}(t))r_{j,k}(g^k_2(L_{j,k}^{-1}(t)))\\
        &+h^k(t)-\alpha_{j,k}(L_{j,k}^{-1}(t))s_{j,k}(0)-\beta_{j,k}(L_{j,k}^{-1}(t))r_{j,k}(0)-h^k(t)|
        \end{align*}
        Put $L_{j,k}^{-1}(t)=y$. Then,
\begin{align}\label{eq:g1h-1}
\nonumber &  |g^k_1(t)-h^k(t)|\\
\nonumber &=|\alpha_{j,k}(y)s_{j,k}(g^k_1(y))+\beta_{j,k}(y)r_{j,k}(g^k_2(y))-\alpha_{j,k}(y)s_{j,k}(0)-\beta_{j,k}(y)r_{j,k}(0)|\\
\nonumber &\leq  |\alpha_{j,k}(y)|(|s_{j,k}(g^k_1(y))-s_{j,k}(0)|)+|\beta_{j,k}(y)|(|r_{j,k}(g^k_2(y))-r_{j,k}(0)|)\\
\nonumber &<|\alpha_{j,k}(y)||g^k_1(y)|+|\beta_{j,k}(y)||g^k_2(y)|\\
 & \leq \|\alpha_{j,k}\|_\infty(|g^k_1(y)-h^k(y)|+|h^k(y)|)+\|\beta_{j,k}\|_\infty(|g^k_2(y)-h^k(y)|+|h^k(y)|),
\end{align}
where $\|\alpha_{j,k}\|_{\infty}=\sup\limits_{y\in I}|\alpha_{j,k}(y)|$ and $\|\beta_{j,k}\|_{\infty}=\sup\limits_{y\in I}|\beta_{j,k}(y)|$.\\
Similarly for $g^k_2$,
\begin{align*}
 |g^k_2(t)-h^k(t)| &< \|\gamma_{j,k}\|_{\infty}(|g^k_1(y)-h^k(y)|+|h^k(y)|)+\|\delta_{j,k}\|_{\infty}(|g^k_2(y)-h^k(y)|+|h^k(y)|),
\end{align*}
where $\|\gamma_{j,k}\|_{\infty}=\sup\limits_{y\in I}|\gamma_{j,k}(y)|$ and $\|\delta_{j,k}\|_{\infty}=\sup\limits_{y\in I}|\delta_{j,k}(y)|$.

Since $\alpha_k=\max\limits_{j=1,\ldots,k}\|\alpha_{j,k}\|_\infty$ and $\beta_k=\max\limits_{j=1,\ldots,k}\|\beta_{j,k}\|_\infty$ and by the construction of $h^k$,  $\|h^k\|_\infty=\frac{1}{2^{k+2}}, $  Eq.\eqref{eq:g1h-1} becomes 
\begin{align}
\nonumber \|g^k_1-h^k\|_{\infty}&<\alpha_k \left(\|g^k_1-h^k\|_{\infty}+\frac{1}{2^{k+2}}\right)+\beta_k\left(\|g^k_2-h^k\|_{\infty}+\frac{1}{2^{k+2}}\right).
\end{align}
This implies
\begin{align}
(1-\alpha_k)\|g^k_1-h^k\|_{\infty}&<\beta_k\|g^k_2-h^k\|_{\infty}+\frac{\alpha_k+\beta_k}{2^{k+2}}. \qquad \label{g^k_1-h^k_1bfrg^k_2-h^k_2}
\end{align}

Similarly,  $\gamma_k=\max\limits_{j=1,\ldots,N}\|\gamma_{j,k}\|_\infty, \quad \delta_k=\max\limits_{j=1,\ldots,N}\|\delta_{j,k}\|_\infty$. Then, similar to Eq.~\eqref{g^k_1-h^k_1bfrg^k_2-h^k_2}, 
\begin{align}
 \|g^k_2-h^k\|_{\infty}&<\frac{1}{1-\delta_k}\Bigg(\gamma_k\|g^k_1-h^k\|_{\infty}+\frac{\gamma_k+\delta_k}{2^{k+2}}\Bigg).  \label{g^k_2-h^k_2}
\end{align}
Substituting Eq.\eqref{g^k_2-h^k_2} in Eq.\eqref{g^k_1-h^k_1bfrg^k_2-h^k_2},
\begin{align}
(1-\alpha_k)\|g^k_1-h^k\|_{\infty} &< \frac{\alpha_k+\beta_k}{2^{k+2}}+\frac{\beta_k}{1-\delta_k}\Bigg(\gamma_k\|g^k_1-h^k\|_{\infty}+\frac{\gamma_k+\delta_k}{2^{k+2}}\Bigg) .  
\end{align}
Rewriting this inequality,
\begin{align*}
\left((1-\alpha_k)-\frac{\beta_k\gamma_k}{1-\delta_k}\right)\|g^k_1-h^k\|_{\infty} 
< \frac{\beta_k(\gamma_k+\delta_k)}{(1-\delta_k)2^{k+2}}+\frac{\alpha_k+\beta_k}{2^{k+2}}.
\end{align*}
Suppose that $(1-\alpha_k)(1-\delta_k)-\beta_k\gamma_k>0$.
Then,
$$ \|g^k_1-h^k\|_{\infty} <\frac{(1-\delta_k)(\alpha_k+\beta_k)+\beta_k(\gamma_k+\delta_k)}{2^{k+2}\big((1-\alpha_k)(1-\delta_k)-\beta_k\gamma_k\big)}.$$
\end{proof}

The preceding estimate becomes particularly useful when the vertical scaling functions are chosen sufficiently small.
\begin{proposition}\label{prop-cnvg}
For each $k \geq 2$, let $\alpha_k=\max\limits_{j=1,\ldots,k}\|\alpha_{j,k}\|_\infty, \quad  \beta_k=\max\limits_{j=1,\ldots,k}\|\beta_{j,k}\|_\infty, \\ \gamma_k=\max\limits_{j=1,\ldots,k}\|\gamma_{j,k}\|_\infty, \quad \delta_k=\max\limits_{j=1,\ldots,k}\|\delta_{j,k}\|_\infty$  and $R_k=\frac{(1-\delta_k)(\alpha_k+\beta_k)+\beta_k(\gamma_k+\delta_k)}{\big((1-\alpha_k)(1-\delta_k)-\beta_k\gamma_k\big)}$. Suppose the functions $\alpha_{j,k}, \beta_{j,k}, \gamma_{j,k}$, and $\delta_{j,k}$ for $j=1, 2, \ldots, k$, are chosen such that 
$\alpha_k,\beta_k,\gamma_k,\delta_k\leq \frac{1}{2^{k+5}}$. Then,
\begin{align}\label{g_1-h bound}
\|g^k_1-h^k\|_{\infty}<\frac{1}{2^{2k+5}}
\quad  \text{and} \quad 
\sum_{k=0}^{\infty}\|g^k_1-h^k\|_{\infty}<\infty.
\end{align}
\end{proposition}
\begin{proof}
Since $\alpha_k,\beta_k,\gamma_k,\delta_k\leq \frac{1}{2^{k+5}}$,  
\begin{align*}
(1-\alpha_k)(1-\delta_k)-\beta_k\gamma_k&\geq (1-\frac{1}{2^{k+5}})(1-\frac{1}{2^{k+5}})-\frac{1}{2^{2k+10}}\\
&=1-\frac{2}{2^{k+5}}=1-\frac{1}{2^{k+4}}>0,
\end{align*}
and 
\begin{align*}
(1-\delta_k)(\alpha_k+\beta_k)+\beta_k(\gamma_k+\delta_k)&=\alpha_k(1-\delta_k)+\beta_k(1+\gamma_k)\\
&\leq \alpha_k+\beta_k(1+\gamma_k)\\
&\leq \frac{1}{2^{k+5}}+\frac{1}{2^{k+5}}(1+\frac{1}{2^{k+5}})=\frac{1}{2^{k+4}}+\frac{1}{2^{2k+10}}.
\end{align*}
Therefore,
\begin{align*}
R_k&\leq\frac{2^{-(k+4)}+2^{-(2k+10)}}{1-2^{-(k+4)}}.
\end{align*}
Note that, for $k\geq 1$,
\begin{align*}
&2^{-(k+6)}+2^{-(k+3)}\leq \frac{1}{128}+\frac{1}{8}<1 \\ \implies &1+2^{-(k+6)}<2-2^{-(k+3)}\\ \implies & 1+2^{-(k+6)}<2(1-2^{-(k+4)})\\  \implies  &2^{-(k+4)}+2^{-(2k+10)}<2^{-(k+3)}(1-2^{-(k+4)})\\ \implies & \frac{2^{-(k+4)}+2^{-(2k+10)}}{1-2^{-(k+4)}}<2^{-(k+3)}.
\end{align*}
Hence, $R_k<2^{-(k+3)},$ which implies
\begin{align*}
\|g^k_1-h^k\|_{\infty}<\frac{1}{2^{2k+5}}
\quad  \text{and} \quad
\sum_{k=0}^{\infty}\|g^k_1-h^k\|_{\infty}=\sum_{k=2}^{\infty}\|g^k_1-h^k\|_{\infty}<\sum_{k=2}^{\infty}\frac{1}{2^{2k+5}}<\infty.
\end{align*}
\end{proof}

For $k=0,1$, set $g_1^0=h^0$, and $g_1^1=h^1.$ By Lemmas~\ref{lem-const} and~\ref{lem-lf}, these functions can be realised as EHVFIFs. For $k \geq 2$, let $g_1^k$ be the EHVFIF constructed above. The following theorem establishes the Schauder basis property.
\begin{theorem}
The sequence $\{g_1^k\}_{k=0}^\infty$ forms a Schauder basis for the space of real-valued continuous functions on the interval $[0,1]$.
\end{theorem}
\begin{proof}
Define a linear operator $T$ on $\mathcal{C}[0,1]$ as
\begin{equation}
    T(g)=\sum_{k=0}^{\infty}d_k(g)g_1^k,
\end{equation}
where $d_k(g)$ are the coefficients of $g$ with respect to the Schauder basis consisting of $h^k$. Then for every $g\in \mathcal{C}[0,1]$,
\begin{align*}
\|(I-T)(g)\|_\infty &=\|\sum\limits_{k=0}^\infty d_k(g)h^k-\sum_{k=0}^{\infty}d_k(g)g_1^k\|_\infty 
\leq \sum\limits_{k=2}^\infty |d_k(g)\||h^k-g_1^k\|_\infty.
\end{align*}
Using Eq.~\eqref{bound for d_k} and Eq.~\eqref{g_1-h bound}, 
\begin{align*}
\|(I-T)(g)\|_\infty&\leq \sum\limits_{k=2}^\infty 2\times 2^{k+2}\|g\|_\infty\frac{1}{2^{2k+5}}\\ &= 8\|g\|_{\infty}\sum\limits_{k=2}^\infty \frac{2^k}{2^{2k+5}}=\frac{8}{32}\|g\|_\infty\sum\limits_{k=2}^\infty \frac{1}{2^k} =\frac{1}{2}\|g\|_{\infty}.
\end{align*}
Thus, $\|I-T\|<1.$ Then, by Proposition~\ref{Tinvprop}, $(I-(I-T))^{-1}=T^{-1}$ exists and is bounded. Since $T$ is linear, $T^{-1}$ is also linear and hence continuous. 

The proof is completed by proving that the sequence of coefficients $\{e_k\}_{k=0}^\infty$ is uniquely determined in the expansion for a given $g$. 

Suppose $g = \sum\limits_{k=0}^\infty e_k g_1^k$. Note that, by the definition of $T$,\\ $$T(h^j)=\sum\limits_{k=0}^{\infty} d_k(h^j)g_1^k= g_1^j,~ j\in\mathbb{N}, $$ since $d_k(h^j)=0,$ for $k\neq j$ and $d_j(h^j)=1$. By the continuity of the linear operator $T^{-1}$,
\begin{align*}
&T^{-1}(g)=T^{-1}\left(\sum\limits_{k=0}^\infty e_k g_1^k\right)= T^{-1}\left(\sum\limits_{k=0}^\infty e_k T(h^k)\right)=\sum\limits_{k=0}^\infty e_kh^k.
\end{align*}
In this form, $T^{-1}(g)$ is expressed as an expansion with respect to the Schauder basis $\{h^k\}_{k=0}^{\infty}$. The coefficients of $T^{-1}(g)$ in the expansion with respect to $\{h^k\}_{k=0}^{\infty}$ are denoted as $d_k(T^{-1}g)$ and are uniquely determined by the property of basis. Hence, $e_k=d_k(T^{-1}g) \ \forall~ k\in \mathbb{N}\cup \{0\}$. Consequently, the coefficients $e_k$ in the expansion of $g$ with respect to $\{g_1^k\}_{k=0}^\infty$ are unique.
\end{proof}

\section{Conclusion}
\noindent A Schauder basis for $C[0,1]$ consisting of Edelstein hidden-variable fractal interpolation functions has been constructed. The basis elements are obtained as EHVFIFs corresponding to sufficiently small perturbations of the classical Schauder basis, with the perturbation controlled by appropriate conditions on the vertical scaling functions. A bounded linear operator relating the classical Schauder basis to the constructed EHVFIFs is shown to be invertible, which establishes the existence and uniqueness of the corresponding basis expansion. Thus, EHVFIFs provide a self-referential basis representation for the continuous functions on $[0,1]$.
\section*{Declarations}
\subsection*{Funding}
\noindent The first author received financial assistance from the Ministry of Education of India in the form of a Research Assistantship.
\subsection*{Data Availability}
\noindent No data is associated with this work.
\subsection*{Competing Interests}
\noindent The authors have no competing interests to declare.


\bibliographystyle{unsrt}
\bibliography{refs}

\end{document}